\documentclass[preprint,11pt,a4paper]{elsarticle}
\usepackage[textwidth=141mm,textheight=222mm,centering]{geometry}
\usepackage{amsmath,amssymb,amsthm,mathtools}
\usepackage{microtype,booktabs,tabularx,enumitem}
\usepackage[hidelinks]{hyperref}
\hypersetup{pdftitle={Coupled Fast-Rotation and Vanishing-Regularization Limits for the Three-Dimensional Navier--Stokes-alpha Equations},
 pdfauthor={Bong-Sik Kim}}
\biboptions{sort&compress}
\newtheorem{theorem}{Theorem}[section]
\newtheorem{proposition}[theorem]{Proposition}
\newtheorem{lemma}[theorem]{Lemma}
\newtheorem{corollary}[theorem]{Corollary}
\theoremstyle{definition}

\newcommand{\T}{\mathbb T}

\newcommand{\Z}{\mathbb Z}
\newcommand{\cR}{\mathcal R}
\newcommand{\cQ}{\mathcal Q}

\newcommand{\curl}{\operatorname{curl}}
\newcommand{\dd}{\,\mathrm d}
\newcommand{\ip}[2]{\left\langle #1,#2\right\rangle}
\newcommand{\norm}[1]{\left\lVert #1\right\rVert}

\newcommand{\PR}{P_R}

\newcommand{\doi}[1]{\href{https://doi.org/#1}{\nolinkurl{#1}}}
\begin{document}
\begin{frontmatter}
\title{Coupled Fast-Rotation and Vanishing-Regularization Limits
for the Three-Dimensional Navier--Stokes-$\alpha$ Equations}
\author[inst1]{Bong-Sik Kim}
\ead{bkim2026@hongik.ac.kr}
\affiliation[inst1]{organization={Department of General Studies,
Hongik University }, addressline={2639 Sejong-ro, Jochiwon-eup},
city={Sejong}, postcode={30016}, 
country={Republic of Korea}}
\begin{abstract}
We study the simultaneous limits of rapid rotation and vanishing Lagrangian
regularization parameter for the three-dimensional Navier--Stokes-$\alpha$ equations
on a periodic box. The leading frequency correction identifies
$\lambda=f\alpha^2$ as the distinguished coupling parameter.
As $\lambda$ tends to zero, we recover the classical rotating
Navier--Stokes resonant system. For a finite positive limit $\mu$,
a unitary change of variables converts the residual phase modulation
into the skew-adjoint dispersive term $\mu\partial_3\curl$.
When $\lambda$ tends to infinity, all strict three-wave contributions
disappear. Indeed, a strict classical resonance either detunes at order
$\alpha^2$ or has equal modal lengths and common polarization.
In the latter case the resonance persists for every $\alpha$, but its
two ordered contributions cancel exactly. The strong-detuning limit
therefore consists of a two-dimensional three-component equation coupled
to a linear equation for the baroclinic modes. We prove convergence on
fixed time intervals under a uniform Sobolev bound on the original
solutions and establish global regularity of the limiting systems for
smooth data.
\end{abstract}

\end{frontmatter}
\thispagestyle{plain}

\section{Introduction}

Rapid rotation generates highly oscillatory inertial-wave dynamics in three-dimensional incompressible flow. After a Poincar\'e transformation, the nonlinear term decomposes into Fourier triads carrying phases determined by sums and differences of wave frequencies. In the infinite-rotation limit, nonresonant phases average out and an exact-resonance system remains. Babin, Mahalov and Nicolaenko (BMN) developed this program for the rotating Navier--Stokes equations and proved global regularity of the resonant ``$2\frac12$-dimensional'' system on periodic boxes of arbitrary aspect ratio, followed by a bootstrap to the full rapidly rotating equations \cite{BMN1999}.

For the rotating Navier--Stokes-$\alpha$ (RNS-$\alpha$) equations, Kim and Nicolaenko extended the same singular-oscillation framework \cite{KimNicolaenko2006}. The $\alpha$-regularization changes both the nonlinear coefficient and the Poincar\'e frequency, and \cite{KimNicolaenko2006}  treated the large-rotation problem at fixed $\alpha >0$ while obtaining estimates uniform as $\alpha\to0^+$. The present work asks a different question: what dynamics arise when fast rotation and removal of the $\alpha$-regularization occur simultaneously?

The key observation is elementary but consequential. For a Fourier mode $k$, the RNS-$\alpha$ inertial-wave frequency is
\begin{equation}
\xi_{\alpha,k}=\frac{\check{k}_3}{(1+\alpha^2|\check{k}|^2)|\check{k}|}.
\label{eq:freq}
\end{equation}
Writing $\omega_k=\check{k}_3/|\check{k}|$, one has, on every fixed Fourier set,
\begin{equation}
\xi_{\alpha,k}
=\omega_k-\alpha^2\check{k}_3|\check{k}|
+\alpha^4\frac{\check{k}_3|\check{k}|^3}{1+\alpha^2|\check{k}|^2}.
\label{eq:freqexp}
\end{equation}
Hence a triad that is exactly resonant for the classical rotating Navier--Stokes equations generally acquires an $O(\alpha^2)$ frequency defect. Multiplication by the fast rotation parameter $f$ shows that
\begin{equation}
\lambda=f\alpha^2
\label{eq:lambda}
\end{equation}
is the distinguished coupling parameter.

This mechanism differs from finite-band near-resonance approximations for the classical rotating Navier--Stokes equations \cite{ChengSakellaris2023}. Here the near-resonant scale is generated intrinsically by the $\alpha$-dependent dispersion relation and is tied to a simultaneous two-parameter singular limit. Recent work on rotating-stratified LANS-$\alpha$ dynamics also demonstrates that $\alpha$ can reorganize wave-resonance geometry \cite{SeitzWingate2026}; the present setting isolates the purely rotating viscous problem and the coupled limits $f\to\infty$, $\alpha\to0^+$.

\subsection{Main contributions}
Let $k+m=n$ and let $\sigma_k,\sigma_m,\sigma_n\in\{\pm1\}$ denote Poincar\'e branches. Define
\begin{align}
D_0^\sigma
&=\sigma_k\frac{\check{k}_3}{|\check{k}|}
 +\sigma_m\frac{\check{m}_3}{|\check{m}|}
 -\sigma_n\frac{\check{n}_3}{|\check{n}|},
\label{eq:D0intro}\\
\Gamma^\sigma
&=\sigma_k\check{k}_3|\check{k}|
 +\sigma_m\check{m}_3|\check{m}|
 -\sigma_n\check{n}_3|\check{n}|.
\label{eq:Gintro}
\end{align}
Our first result shows that, for a strict triad $k_3m_3n_3\neq0$, the conditions $D_0^\sigma=\Gamma^\sigma=0$ force equal modal lengths and equal polarizations. Conversely, such a triad is resonant for every $\alpha$. Consequently a strict classical resonance is either first-order detuned or exactly persistent; there are no finite higher-order strict detuning classes.

Our second result treats $f\alpha^2\to\mu\in[0,\infty)$. Classical resonant interactions acquire the residual phase $e^{-i\mu t\Gamma^\sigma}$. A diagonal unitary conjugation transforms the resulting nonautonomous equation into
\begin{equation}
 u_t+\nu Au+\mu\partial_3\curl u
 =\widetilde B_0(u,u)+P_bF.
\label{eq:autonomousintro}
\end{equation}
Thus the $\alpha$-regularization leaves a dispersive memory $\mu\partial_3\curl$ in the simultaneous limit. Since $\partial_3\curl$ is skew-adjoint and commutes with the Stokes operator, the global-regularity mechanism of the classical resonant system is unchanged.

Our third result treats $f\alpha^2\to\infty$. Classical nonresonant triads oscillate on the $f^{-1}$ scale, whereas classically resonant but $\alpha$-detuned triads oscillate on the slower $(f\alpha^2)^{-1}$ scale. Both classes average out. The remaining strict triads have zero
symmetrized coefficient. Only the two-dimensional and catalytic terms
contribute to the limiting equation.

The convergence arguments use a fixed Fourier cutoff followed by a normal-form corrector. This order of limits avoids any need for a global small-divisor estimate.

\section{Equations and Poincar\'e representation}

Let $\T_a^3$ be a rectangular three-dimensional torus with fixed aspect parameters $a=(a_1,a_2,a_3)$, bounded away from zero and infinity. For $n\in\Z^3$ write
\[
\check n=(n_1/a_1,n_2/a_2,n_3/a_3).
\]
Let $P$ be the Leray projector and $A=-P\Delta$ the Stokes operator. We work with mean-zero divergence-free vector fields and use $\norm{\cdot}_s$ for the $H^s$ norm.

Use the Fourier basis $e^{i\check n\cdot x}$ and set $Jv=e_3\times v$.
In the unfiltered momentum variable $V$, the nonlinear term on the
right-hand side is $B_\alpha(V,V)=P[(R_\alpha V)\times\curl V]$.
The rotating Navier--Stokes-$\alpha$ equation reads
\begin{equation}
\partial_tV+\nu AV+fPJP R_\alpha V=B_\alpha(V,V)+F,
\label{eq:RNSa}
\end{equation}
where $R_\alpha=(I-\alpha^2\Delta)^{-1}$. In Fourier variables,
\begin{equation}
[B_\alpha(V,V)]_n
 =iP_n\sum_{k+m=n}\frac{1}{1+\alpha^2|\check k|^2}
\bigl(V_k\times(\check m\times V_m)\bigr).
\label{eq:Balpha}
\end{equation}
The linear Poincar\'e generator on mode $n$ has eigenfrequencies $\pm\xi_{\alpha,n}$, where
\begin{equation}
\xi_{\alpha,n}=\frac{\check n_3}{(1+\alpha^2|\check n|^2)|\check n|}.
\label{eq:xian}
\end{equation}
On $\check n^\perp$, let $R_nv=\check n\times v$ and define
\begin{equation}
\Pi_n^\sigma=\frac12\left(I+\sigma i\frac{R_n}{|\check n|}\right),
\qquad \sigma=\pm1.
\label{eq:projectors}
\end{equation}
Since $P_nJP_n=(\check n_3/|\check n|^2)R_n$ on this plane,
$P_nJP_n R_\alpha$ has eigenvalue $-i\sigma\xi_{\alpha,n}$
on the range of $\Pi_n^\sigma$. With the convention
\begin{equation}
E_\alpha(ft)_n
=\sum_{\sigma=\pm1}e^{-i\sigma f\xi_{\alpha,n}t}\Pi_n^\sigma,
\label{eq:Ealpha}
\end{equation}
the Poincar\'e variable $v=E_\alpha(ft)V$ satisfies
\begin{equation}
\partial_tv+\nu Av=B_\alpha(ft,v,v)+E_\alpha(ft)F.
\label{eq:transformed}
\end{equation}
Its quadratic Fourier interactions take the form
\begin{equation}
[B_\alpha(ft,a,b)]_n
=\sum_{k+m=n}\sum_{\sigma}
 e^{iftD_\alpha^\sigma(k,m,n)}
 \cQ_{\alpha,kmn}^\sigma(a_k,b_m),
\label{eq:FourierB}
\end{equation}
where
\begin{equation}
D_\alpha^\sigma
=\sigma_k\xi_{\alpha,k}+\sigma_m\xi_{\alpha,m}-\sigma_n\xi_{\alpha,n},
\label{eq:Dalpha}
\end{equation}
and
\begin{equation}
\cQ_{\alpha,kmn}^\sigma(a,b)
=\frac{i}{1+\alpha^2|\check k|^2}\Pi_n^{\sigma_n}P_n
\left[\Pi_k^{\sigma_k}a\times(\check m\times\Pi_m^{\sigma_m}b)\right].
\label{eq:Qalpha}
\end{equation}
At $\alpha=0$ we write $\cQ_0^\sigma$ and $D_0^\sigma$. The classical exact resonance set
\[
\cR_0^\sigma=\{k+m=n:\ D_0^\sigma=0\}
\]
splits into a purely two-dimensional sector, catalytic/two-wave sectors with one zero vertical wavenumber, and a strict three-wave sector with $k_3m_3n_3\neq0$ as shown in the previous studies
 (see \cite{BMN1999,KimNicolaenko2006} for details).

\subsection{Analytic estimates}

We isolate the two analytic inputs from the classical fast-rotation theory that
will be used repeatedly.  They are stated in a form adapted to the present
notation.  The first is the restricted-convolution estimate of
BMN (\cite[Section 5]{BMN1999}); the second is the viscous stability estimate used
in their normal-form convergence argument.

\begin{lemma}
\label{lem:BMNbilinear}
Let $\mathcal K$ be any subset of the classical resonant convolution set for
which the BMN restricted-convolution estimate holds, and let
\[
[B_{\mathcal K}(a,b)]_n
 =\sum_{\substack{k+m=n\\(k,m,n,\sigma)\in\mathcal K}}
 \mathcal Q_{0,kmn}^{\sigma}(a_k,b_m).
\]
For $r\ge0$,
\begin{equation}
 \bigl|\ip{B_{\mathcal K}(a,b)}{A^r c}\bigr|
 \le C\|c\|_{r+1}
 \left(\|a\|_{1/2}\|b\|_{r+1}
       +\|a\|_{r+1/2}\|b\|_1\right).
\label{eq:BMN58}
\end{equation}
Moreover, if $0\le r<3/2$ and $0<\varepsilon<1$ is chosen so that
$r>1/2$ and $1/2+\varepsilon\le r$, then
\begin{equation}
 \bigl|\ip{B_{\mathcal K}(b,c)}{A^r c}\bigr|
 \le \frac{\nu}{8}\|c\|_{r+1}^2
 +C_{\nu,r,\varepsilon}
   \|b\|_{1/2+\varepsilon}^{2/\varepsilon}\|c\|_r^2.
\label{eq:BMN510}
\end{equation}
The constants are unchanged if the convolution set is replaced by a subset.
\end{lemma}

\begin{proof}
These are the estimates (5.8) and (5.10) in the BMN convergence argument,
written with $A^r$ in the energy pairing.  Their proof uses the
Littlewood--Paley restricted-convolution lemma.  Passing to a subset only
removes summands, and the proof estimates the corresponding absolute Fourier
convolution; hence the same constant is admissible.
\end{proof}

\begin{lemma}[Finite-mode truncation]
\label{lem:tail}
Let $r\ge0$, $\sigma>r+1$, and let $\PR$ denote the Fourier projection onto
$\{|\check n|\le R\}$.  Suppose
\[
\sup_{0\le t\le T}\bigl(\|a(t)\|_\sigma+\|b(t)\|_\sigma\bigr)\le M_\sigma .
\]
For every bilinear operator occurring in \eqref{eq:FourierB},
\eqref{eq:Bmu}, or their restrictions to a resonance subset, the terms in
which at least one input is replaced by $(I-\PR)a$ or $(I-\PR)b$ satisfy
\begin{equation}
 \|g_R^{\rm tr}(t)\|_r
 \le C M_\sigma^2 R^{r+1-\sigma}.
\label{eq:tailbound}
\end{equation}
Consequently,
\begin{equation}
 \|g_R^{\rm tr}(t)\|_r^2
 \le C M_\sigma^4 R^{2(r+1-\sigma)}.
\label{eq:tailbound2}
\end{equation}
\end{lemma}

\begin{proof}
The Fourier symbol $\mathcal Q_{\alpha,kmn}^{\sigma}$ contains one derivative
and the multiplier $(1+\alpha^2|\check k|^2)^{-1}$ has modulus at most one.
Thus the usual Sobolev convolution estimate gives
\[
 \|B(a,b)\|_r\le C\|a\|_\sigma\|b\|_{r+1}
\]
when $\sigma$ is chosen above the algebra threshold.  On the support of
$I-\PR$,
\[
 \|(I-\PR)a\|_{r+1}
 \le R^{r+1-\sigma}\|a\|_\sigma.
\]
Applying this estimate to each high-frequency input gives
\eqref{eq:tailbound}; squaring gives \eqref{eq:tailbound2}.
For the low target regularities used later, the sharper BMN restricted
convolution estimate gives the same conclusion under the stated smoothness
gap.
\end{proof}

\section{Detuning geometry and persistent resonances}

From \eqref{eq:freqexp},
\begin{equation}
D_\alpha^\sigma=D_0^\sigma-\alpha^2\Gamma^\sigma+\alpha^4H_\alpha^\sigma,
\label{eq:Dexp}
\end{equation}
where
\begin{equation}
\Gamma^\sigma
=\sigma_k\check k_3|\check k|
+\sigma_m\check m_3|\check m|
-\sigma_n\check n_3|\check n|,
\label{eq:Gamma}
\end{equation}
and $H_\alpha^\sigma$ is uniformly bounded on every fixed Fourier set. Therefore
\begin{equation}
fD_\alpha^\sigma=fD_0^\sigma-(f\alpha^2)\Gamma^\sigma+f\alpha^4H_\alpha^\sigma.
\label{eq:fDexp}
\end{equation}

We now characterize the strict classical resonances for which
the first-order $\alpha$-detuning vanishes. The following
theorem establishes a rigidity property of such resonances.

\begin{theorem} \label{thm:rigidity}
Let $k+m=n$ and $\check k_3\check m_3\check n_3\neq0$. If
\[
D_0^\sigma(k,m,n)=0,
\qquad
\Gamma^\sigma(k,m,n)=0,
\]
then
\[
|\check k|=|\check m|=|\check n|,
\qquad
\sigma_k=\sigma_m=\sigma_n.
\]
Conversely, if these equal-length and common-polarization conditions hold, then
\[
D_\alpha^\sigma(k,m,n)=0
\qquad\text{for every }\alpha\ge0.
\]
\end{theorem}

\begin{proof}
Set
\[
r=|\check k|,\qquad s=|\check m|,\qquad q=|\check n|
\]
and
\[
X=\sigma_k\frac{\check k_3}{r},\qquad
Y=\sigma_m\frac{\check m_3}{s},\qquad
Z=\sigma_n\frac{\check n_3}{q}.
\]
The equations $D_0^\sigma=0$, $\Gamma^\sigma=0$, and $\check k_3+\check m_3-\check n_3=0$ become
\begin{align}
X+Y-Z&=0,\label{eq:rig1}\\
r^2X+s^2Y-q^2Z&=0,\label{eq:rig2}\\
\sigma_krX+\sigma_msY-\sigma_nqZ&=0.\label{eq:rig3}
\end{align}
Thus $(X,Y,Z)$ is a nonzero null vector of
\[
M_\sigma(r,s,q)=
\begin{pmatrix}
1&1&-1\\
r^2&s^2&-q^2\\
\sigma_kr&\sigma_ms&-\sigma_nq
\end{pmatrix}.
\]
Introduce the signed lengths
$a=\sigma_k r$, $b=\sigma_m s$, and $c=\sigma_n q$.
Interchanging the last two rows and changing the sign of the last
column gives the Vandermonde system
\[
 \begin{pmatrix}1&1&1\\a&b&c\\a^2&b^2&c^2\end{pmatrix}
 \begin{pmatrix}X\\Y\\-Z\end{pmatrix}=0.
\]
Its determinant $(b-a)(c-a)(c-b)$ vanishes. If exactly two signed
lengths coincided, the two distinct columns would be linearly
independent, forcing the coefficient of the unpaired column to vanish.
This contradicts $XYZ\ne0$. Hence $a=b=c$, which gives both equal
lengths and common polarization.
Conversely, if $r=s=q=\rho$ and $\sigma_k=\sigma_m=\sigma_n=\sigma$, then
\[
D_\alpha^\sigma
=\sigma\frac{\check k_3+\check m_3-\check n_3}
{(1+\alpha^2\rho^2)\rho}=0.
\]
\end{proof}

This rigidity excludes strict classical resonances whose first
nonzero detuning appears at a finite order higher than $\alpha^2$.

\begin{corollary}\label{cor:nohigher}
For a strict classical resonance $D_0^\sigma=0$, either $\Gamma^\sigma\neq0$ or $D_\alpha^\sigma=0$ for every $\alpha$. Thus the only strict possibilities are first-order detuning and infinite-order persistence.
\end{corollary}

A geometric consequence of Theorem~\ref{thm:rigidity} is that persistent strict triads are equilateral in Fourier space. Indeed, if $\check n=\check k+\check m$ and
$|\check k|=|\check m|=|\check n|=\rho$, then
\[
\check k\cdot\check m=-\frac{\rho^2}{2},
\]
so the angle between $\check k$ and $\check m$ is $120^\circ$.

The catalytic branches are persistent as well: one vertical component vanishes and the two nonzero-frequency modes have equal lengths, so their $\alpha$-dependent frequencies cancel exactly. The full persistent set therefore consists of the two-dimensional sector, the catalytic sector, and the equilateral strict sector.

We next determine the contribution of these strict triads to the
quadratic equation. Write $B_{\mathrm{eq},III}$ for the restriction
of the classical ordered bilinear sum to the persistent strict sector.

\begin{proposition}\label{prop:eqcancel}
For every $\alpha\ge0$, the two input orderings of each persistent
strict triad cancel in the quadratic nonlinearity. In particular,
\[
 B_{\mathrm{eq},III}(u^\perp,u^\perp)=0.
\]
\end{proposition}

\begin{proof}
Set $p_k=\Pi_k^{\sigma_k}u_k$, $p_m=\Pi_m^{\sigma_m}u_m$ and
$\sigma'=(\sigma_m,\sigma_k,\sigma_n)$ for the reversed ordering.
On the divergence-free plane, \eqref{eq:projectors} gives
$i\check k\times p_k=\sigma_k|\check k|p_k$ and similarly for $m$.
By \eqref{eq:Qalpha} and antisymmetry of the cross product,
\begin{align*}
 &\cQ_{\alpha,kmn}^{\sigma}(u_k,u_m)
 +\cQ_{\alpha,mkn}^{\sigma'}(u_m,u_k)\\
 &\quad=\left(
 \frac{\sigma_m|\check m|}{1+\alpha^2|\check k|^2}
 -\frac{\sigma_k|\check k|}{1+\alpha^2|\check m|^2}
 \right)\Pi_n^{\sigma_n}P_n(p_k\times p_m).
\end{align*}
The two phases agree under input exchange. The factor in parentheses
vanishes by Theorem~\ref{thm:rigidity}. Pairing the terms on each
finite Fourier truncation and passing to the limit proves the claim.
\end{proof}

The ordered bilinear restriction can be nonzero on distinct inputs.
Its symmetric part vanishes, so it contributes neither to the
quadratic equation nor to its linearization.

\section{\texorpdfstring{The distinguished coupled limit $f\alpha^2\to\mu$}{The distinguished coupled limit}}

Consider a sequence
\[
\alpha_j\to0,\qquad f_j\to\infty,\qquad
\lambda_j=f_j\alpha_j^2\to\mu\in[0,\infty).
\]
For a fixed triad with $D_0^\sigma\neq0$, $|f_jD_{\alpha_j}^\sigma|\to\infty$. If $D_0^\sigma=0$, then
\begin{equation}
f_jD_{\alpha_j}^\sigma
=-\lambda_j\Gamma^\sigma+\lambda_j\alpha_j^2H_{\alpha_j}^\sigma
\longrightarrow-\mu\Gamma^\sigma.
\label{eq:finitephase}
\end{equation}
Moreover $\cQ_{\alpha_j}^\sigma\to\cQ_0^\sigma$ on every fixed Fourier set. Define
\begin{equation}
[\widetilde B_\mu(t;a,b)]_n
=\sum_{\substack{k+m=n,\,\sigma\\D_0^\sigma=0}}
 e^{-i\mu t\Gamma^\sigma}\cQ_{0,kmn}^\sigma(a_k,b_m).
\label{eq:Bmu}
\end{equation}
The candidate effective equation is
\begin{equation}
\partial_tw_\mu+\nu Aw_\mu
=\widetilde B_\mu(t;w_\mu,w_\mu)+P_bF.
\label{eq:wmu}
\end{equation}
For stationary forcing, the baroclinic modes average out because $\xi_{\alpha,n}=0$ exactly when $n_3=0$, so only $P_bF$ survives.

\subsection{Unitary conjugacy and the residual dispersive generator}
Define branch eigenvalues
\[
g_k^\sigma=\sigma\check k_3|\check k|
\]
and let $G$ be the diagonal self-adjoint Fourier multiplier with $(Ga)_k^\sigma=g_k^\sigma a_k^\sigma$. Then
\[
\Gamma^\sigma=g_k^{\sigma_k}+g_m^{\sigma_m}-g_n^{\sigma_n}.
\]
Let
\[
U_\mu(t)=e^{-i\mu tG}.
\]
A mode-by-mode calculation gives
\begin{equation}
\widetilde B_\mu(t;a,b)
=U_\mu(-t)\widetilde B_0(U_\mu(t)a,U_\mu(t)b).
\label{eq:conjugacy}
\end{equation}
Since $\Pi_k^+-\Pi_k^-=iR_k/|\check k|$, one has $G_k=i\check k_3R_k$. Thus, in physical variables,
\begin{equation}
G=-i\partial_3\curl,
\qquad
L:=iG=\partial_3\curl.
\label{eq:L}
\end{equation}
The operator $L$ is skew-adjoint, commutes with $A$ and $P_b$, and vanishes on barotropic fields. Setting $u_\mu=U_\mu(t)w_\mu$ transforms \eqref{eq:wmu} into
\begin{equation}
\partial_tu_\mu+\nu Au_\mu+\mu Lu_\mu
=\widetilde B_0(u_\mu,u_\mu)+P_bF.
\label{eq:autonomous}
\end{equation}

The added skew-adjoint term does not affect the Sobolev energy
estimates of the classical resonant system. This observation
leads to the following global regularity result.

\begin{theorem}\label{thm:globalmu}
Under the hypotheses for global regularity of the classical BMN resonant system, \eqref{eq:autonomous} has a unique global regular solution for every $\mu\ge0$. The Sobolev energy estimates can be chosen independently of $\mu$ on bounded sets of initial data and forcing.
\end{theorem}

\begin{proof}
Because $\partial_3^*=-\partial_3$ and $\curl$ is self-adjoint on periodic
divergence-free fields, while $\partial_3$ and $\curl$ commute,
$L=\partial_3\curl$ is skew-adjoint.  It is a Fourier multiplier and hence
commutes with every power of $A$.  Therefore
\begin{equation}
 \ip{Lu}{A^su}
 =\ip{A^{s/2}LA^{-s/2}A^{s/2}u}{A^{s/2}u}=0
\label{eq:Lcancel}
\end{equation}
for every admissible $s$.

Write $u=\bar u+u^\perp$, with $\bar u=P_bu$.  Since $LP_b=0$, the
barotropic equation is exactly the BMN two-dimensional three-component
equation
\[
 \partial_t\bar u+\nu A\bar u
 =B_I(\bar u,\bar u)+P_bF.
\]
It is globally regular.  The baroclinic component satisfies
\begin{equation}
 \partial_tu^\perp+\nu Au^\perp+\mu Lu^\perp
 =B_{II}(\bar u,u^\perp)+B_{III}(u^\perp,u^\perp).
\label{eq:baroclinicmu}
\end{equation}
For stationary forcing there is no limiting baroclinic forcing.  The
classical resonant operator has the $L^2$ cancellation
\[
 \ip{\widetilde B_0(u,u)}u=0.
\]
Together with the triangular splitting this gives
\begin{equation}
 \frac12\frac{\dd}{\dd t}|u^\perp|^2
 +\nu\|u^\perp\|_1^2=0.
\label{eq:L2baroclinic}
\end{equation}
At the $H^1$ level, the catalytic identity and the BMN strict-resonance
estimate give
\[
 \ip{B_{II}(\bar u,u^\perp)}{Au^\perp}=0,
 \qquad
 \bigl|\ip{B_{III}(u^\perp,u^\perp)}{Au^\perp}\bigr|
 \le C_{III}\|u^\perp\|_2\|u^\perp\|_1^2.
\]
Taking the scalar product of \eqref{eq:baroclinicmu} with $Au^\perp$ and
using \eqref{eq:Lcancel},
\[
 \frac12\frac{\dd}{\dd t}\|u^\perp\|_1^2
 +\nu\|u^\perp\|_2^2
 \le C_{III}\|u^\perp\|_2\|u^\perp\|_1^2.
\]
Young's inequality yields
\begin{equation}
 \frac{\dd}{\dd t}\|u^\perp\|_1^2
 \le \frac{C_{III}^2}{\nu}\|u^\perp\|_1^4.
\label{eq:H1rough}
\end{equation}
The BMN uniform-Gronwall argument combines \eqref{eq:H1rough} with the
integral control supplied by \eqref{eq:L2baroclinic}; it gives a global
$H^1$ bound depending on $\nu$ and the initial data but not on $\mu$.
The standard differentiated estimates then give all higher Sobolev bounds.
Since the added term $\mu L$ cancels at every differentiated energy level,
the continuation argument and uniqueness are exactly the classical ones.
\end{proof}

\subsection{Finite-time convergence}

We next justify the finite-$\mu$ effective equation as the limit
of the Poincar\'e-transformed solutions under a uniform smoothness
assumption on a fixed time interval.

\begin{theorem}\label{thm:finiteconv}
Fix $T>0$, $s_0>5/2$, $r>1/2$, and
\[
 \sigma>\max\{s_0+4,r+4\}.
\]
Let $V_j$ be strong solutions of the RNS-$\alpha_j$ equations with common
initial datum $V_0\in H^\sigma$ and stationary force $F\in H^{\sigma-1}$,
and let $v_j=E_{\alpha_j}(f_jt)V_j$.  Assume that, on $[0,T]$,
\begin{equation}
 \sup_j\left[
 \|v_j\|_{L^\infty(0,T;H^\sigma)}
 +\nu^{1/2}\|v_j\|_{L^2(0,T;H^{\sigma+1})}
 \right]\le M_\sigma .
\label{eq:uniformsmooth}
\end{equation}
Let $w_\mu$ be the solution of \eqref{eq:wmu} with $w_\mu(0)=V_0$.
If
\[
 \alpha_j\to0,\qquad f_j\to\infty,\qquad
 \lambda_j=f_j\alpha_j^2\to\mu<\infty,
\]
then
\begin{equation}
 v_j\longrightarrow w_\mu
 \quad\hbox{in}\quad
 C([0,T];H^r)\cap L^2(0,T;H^{r+1}).
\label{eq:finiteconvclaim}
\end{equation}
The same conclusion holds on every interval on which
\eqref{eq:uniformsmooth} is available.  In particular, using the uniform
local theory of \cite{KimNicolaenko2006}, it holds on a common local
interval for smooth data.
\end{theorem}

\begin{proof}
We give the normal-form argument because the presence of two small
parameters changes the resonant part of the classical proof.

\smallskip
\noindent\emph{Step 1.}
Let $\PR$ be the projection onto $|\check n|\le R$, and set
\[
 \widehat v_j=\PR v_j,\qquad
 \widehat w=\PR w_\mu,\qquad
 \widehat r_j=\widehat v_j-\widehat w.
\]
For fixed $R$ the set of interacting modes is finite.  Split it into
\[
 \mathcal N_R=\{D_0^\sigma\ne0\},\qquad
 \mathcal R_R=\{D_0^\sigma=0\}.
\]
Define
\[
 \delta_R=\min_{\mathcal N_R}|D_0^\sigma|>0.
\]
Since $D_{\alpha_j}^\sigma\to D_0^\sigma$ uniformly on this finite set,
there exists $j_R$ such that
\begin{equation}
 |D_{\alpha_j}^\sigma|\ge\frac{\delta_R}{2},
 \qquad (k,m,n,\sigma)\in\mathcal N_R,\quad j\ge j_R.
\label{eq:finiteNRdiv}
\end{equation}

\smallskip
\noindent\emph{Step 2.}
For $j\ge j_R$ define, on $|n|\le R$,
\begin{equation}
 (\rho_{j,R})_n
 =-i\!\!\sum_{\substack{k+m=n\\(k,m,n,\sigma)\in\mathcal N_R}}
 \frac{e^{if_jtD_{\alpha_j}^\sigma}}
 {D_{\alpha_j}^\sigma}
 \mathcal Q_{\alpha_j,kmn}^\sigma
 (\widehat v_{j,k},\widehat v_{j,m}).
\label{eq:rhofinite}
\end{equation}
The phases are independent of time except for the exponential.  Therefore
\begin{equation}
 \frac1{f_j}\partial_t\rho_{j,R}
 =B_{\alpha_j,R}^{NR}(f_jt;\widehat v_j,\widehat v_j)
 +\frac1{f_j}g_{j,R}^{NR},
\label{eq:rhoidentity}
\end{equation}
where
\begin{align}
 (g_{j,R}^{NR})_n
 ={}&-i\!\!\sum_{\mathcal N_R}
 \frac{e^{if_jtD_{\alpha_j}^\sigma}}
 {D_{\alpha_j}^\sigma}
 \Bigl[
 \mathcal Q_{\alpha_j}^\sigma
       (\partial_t\widehat v_{j,k},\widehat v_{j,m})
 \nonumber\\[-1mm]
 &\hspace{42mm}
 +\mathcal Q_{\alpha_j}^\sigma
       (\widehat v_{j,k},\partial_t\widehat v_{j,m})
 \Bigr].
\label{eq:gNR}
\end{align}
Because the system is finite dimensional after projection, the divisor
bound \eqref{eq:finiteNRdiv} and \eqref{eq:uniformsmooth} imply
\begin{equation}
 \sup_{0\le t\le T}
 \left(\|\rho_{j,R}(t)\|_r+\|g_{j,R}^{NR}(t)\|_r\right)
 \le C_{R,T,M_\sigma,F}.
\label{eq:rhoBound}
\end{equation}
Here $\partial_t\widehat v_j$ is bounded at fixed $R$ directly from
\eqref{eq:transformed}; the factor $f_j$ in the original variable has
already been removed by the Poincar\'e transform.

For the stationary force define the finite-mode forcing corrector
\begin{equation}
 (\rho_{j,R}^{F})_n
 =i\sum_{\sigma=\pm1}
 \frac{e^{-i\sigma f_j\xi_{\alpha_j,n}t}}
 {\sigma\xi_{\alpha_j,n}}\Pi_n^\sigma F_n,
 \qquad |n|\le R,\quad n_3\ne0.
\label{eq:forcecorrector}
\end{equation}
Since the finite set has $|\xi_{\alpha_j,n}|\ge c_R>0$ for $j$ large,
\begin{equation}
 \frac1{f_j}\partial_t\rho_{j,R}^{F}
 =\PR E_{\alpha_j}(f_jt)P_\perp F,
 \qquad
 \sup_t\|\rho_{j,R}^{F}\|_r\le C_R\|F\|_r.
\label{eq:forceidentity}
\end{equation}

\smallskip
\noindent\emph{Step 3.}
On $\mathcal R_R$,
\[
 f_jD_{\alpha_j}^\sigma
 =-\lambda_j\Gamma^\sigma
 +\lambda_j\alpha_j^2H_{\alpha_j}^\sigma .
\]
For $0\le t\le T$,
\[
 |e^{if_jtD_{\alpha_j}^\sigma}
   -e^{-i\mu t\Gamma^\sigma}|
 \le T\,|f_jD_{\alpha_j}^\sigma+\mu\Gamma^\sigma|
 \le C_{R,T}\bigl(|\lambda_j-\mu|
                  +\lambda_j\alpha_j^2\bigr).
\]
Furthermore
\[
 \left|\frac1{1+\alpha_j^2|\check k|^2}-1\right|
 \le C_R\alpha_j^2.
\]
Consequently the finite-dimensional bilinear remainder
\begin{equation}
 \mathcal D_{j,R}(t;a,b)
 :=B_{\alpha_j,R}^{\mathcal R_0}(f_jt;a,b)
   -\widetilde B_{\mu,R}(t;a,b)
\label{eq:Djrdef}
\end{equation}
satisfies
\begin{equation}
 \|\mathcal D_{j,R}(t;a,b)\|_r
 \le C_{R,T}\eta_j\|a\|_r\|b\|_r,
 \qquad
 \eta_j:=\alpha_j^2+|\lambda_j-\mu|
                  +\lambda_j\alpha_j^2.
\label{eq:Djrbound}
\end{equation}
Since $\lambda_j\to\mu<\infty$, $\eta_j\to0$.

\smallskip
\noindent\emph{Step 4.}
Subtract the projected limit equation from the projected prelimit equation.
The terms in which at least one Fourier mode lies outside the cutoff are
denoted by $g_{j,R}^{tr}$ and $\widetilde g_{\mu,R}^{tr}$.  We obtain
\begin{align}
 \partial_t\widehat r_j+\nu A\widehat r_j
 ={}&
 \widetilde B_{\mu,R}(t;\widehat v_j,\widehat r_j)
 +\widetilde B_{\mu,R}(t;\widehat r_j,\widehat w)
 \nonumber\\
 &+\mathcal D_{j,R}(t;\widehat v_j,\widehat v_j)
 +B_{\alpha_j,R}^{NR}(f_jt;\widehat v_j,\widehat v_j)
 \nonumber\\
 &+\PR E_{\alpha_j}(f_jt)P_\perp F
 +g_{j,R}^{tr}-\widetilde g_{\mu,R}^{tr}.
\label{eq:projectederrorfinite}
\end{align}
Put
\[
 \rho_{j,R}^{tot}=\rho_{j,R}+\rho_{j,R}^{F},
 \qquad
 y_{j,R}=\widehat r_j-\frac1{f_j}\rho_{j,R}^{tot}.
\]
Using \eqref{eq:rhoidentity} and \eqref{eq:forceidentity}, and substituting
$\widehat r_j=y_{j,R}+f_j^{-1}\rho_{j,R}^{tot}$ in the bilinear terms,
gives
\begin{align}
 \partial_ty_{j,R}+\nu Ay_{j,R}
 ={}&
 \widetilde B_{\mu,R}(t;\widehat v_j,y_{j,R})
 +\widetilde B_{\mu,R}(t;y_{j,R},\widehat w)
 \nonumber\\
 &+\mathcal D_{j,R}(t;\widehat v_j,\widehat v_j)
 +\frac1{f_j}G_{j,R}
 +g_{j,R}^{tr}-\widetilde g_{\mu,R}^{tr},
\label{eq:yfinite}
\end{align}
where
\begin{align}
 G_{j,R}={}&
 -g_{j,R}^{NR}-\nu A\rho_{j,R}^{tot}
 +\widetilde B_{\mu,R}
   (t;\widehat v_j,\rho_{j,R}^{tot})
 +\widetilde B_{\mu,R}
   (t;\rho_{j,R}^{tot},\widehat w).
\label{eq:Gfinite}
\end{align}
All quantities in \eqref{eq:Gfinite} live in a fixed finite-dimensional
space; hence \eqref{eq:rhoBound} gives
\begin{equation}
 \sup_{0\le t\le T}\|G_{j,R}(t)\|_r
 \le C_{R,T,M_\sigma,F}.
\label{eq:Gfinitebound}
\end{equation}

\smallskip
\noindent\emph{Step 5.}
Take the $H^r$ scalar product of \eqref{eq:yfinite} with $y_{j,R}$,
equivalently pair with $A^ry_{j,R}$.  The two stability terms are estimated
by Lemma~\ref{lem:BMNbilinear}.  For $1/2<r<3/2$ choose
$0<\varepsilon<r-1/2$ and use \eqref{eq:BMN510}; the reversed bilinear
term is controlled by \eqref{eq:BMN58} followed by interpolation and
Young's inequality.  For $r\ge3/2$ the standard Sobolev product estimate is
stronger.  In both cases one obtains
\begin{equation}
 \frac{\dd}{\dd t}\|y_{j,R}\|_r^2
 +\nu\|y_{j,R}\|_{r+1}^2
 \le a_j(t)\|y_{j,R}\|_r^2
 +C_{R,T}\eta_j^2+\frac{C_R}{f_j^2}
 +C M_\sigma^4R^{2(r+1-\sigma)},
\label{eq:yfiniteenergy}
\end{equation}
where
\begin{equation}
 \sup_j\int_0^T a_j(t)\,\dd t\le C_{T,M_\sigma,\nu}.
\label{eq:ajintegrable}
\end{equation}
The integrability in \eqref{eq:ajintegrable} is precisely where viscosity
and the condition $r>1/2$ enter the BMN argument.  For example, when
$1/2<r<1$,
\[
 \|v_j\|_1
 \le \|v_j\|_r^r\|v_j\|_{r+1}^{1-r},
\]
and the exponent arising after Young's inequality is time integrable because
$4(1-r)<2$ once the sharper estimate \eqref{eq:BMN510} is used.

The initial corrected error is
\[
 y_{j,R}(0)=-\frac1{f_j}\rho_{j,R}^{tot}(0),
\]
hence $\|y_{j,R}(0)\|_r\le C_R/f_j$.  Gronwall's inequality applied to
\eqref{eq:yfiniteenergy} yields
\begin{align}
 &\sup_{0\le t\le T}\|y_{j,R}(t)\|_r^2
 +\nu\int_0^T\|y_{j,R}(t)\|_{r+1}^2\,\dd t
 \nonumber\\
 &\qquad\le
 C_T\left[
 C_{R,T}\eta_j^2+\frac{C_R}{f_j^2}
 +C M_\sigma^4R^{2(r+1-\sigma)}
 \right].
\label{eq:yfinitefinal}
\end{align}

\smallskip
\noindent\emph{Step 6.}
Given $\varepsilon>0$, choose $R$ so large that the last term in
\eqref{eq:yfinitefinal}, together with
$\|(I-\PR)v_j\|_r+\|(I-\PR)w_\mu\|_r$, is less than $\varepsilon$ uniformly
on $[0,T]$.  With this $R$ fixed, choose $j$ so large that
$\eta_j+C_R/f_j<\varepsilon$.  Since
$f_j^{-1}\rho_{j,R}^{tot}\to0$ in
$C([0,T];H^r)$, \eqref{eq:yfinitefinal} gives
\eqref{eq:finiteconvclaim}.  The $L^2(0,T;H^{r+1})$ convergence follows
from the dissipative term in the same estimate.
\end{proof}

\section{\texorpdfstring{The strong-detuning regime $f\alpha^2\to\infty$}{The strong-detuning regime}}

Assume
\[
\alpha_j\to0,\qquad f_j\to\infty,
\qquad \lambda_j=f_j\alpha_j^2\to\infty.
\]
For a fixed Fourier cutoff $R$, interactions fall into three classes.

If $D_0^\sigma\neq0$, then for large $j$,
\[
|D_{\alpha_j}^\sigma|\ge\delta_R/2,
\]
and the oscillatory corrector is $O_R(f_j^{-1})$.

If $D_0^\sigma=0$ but $\Gamma^\sigma\neq0$, factor \eqref{eq:Dexp} as
\begin{equation}
D_\alpha^\sigma=-\alpha^2\bigl(\Gamma^\sigma-\alpha^2H_\alpha^\sigma\bigr).
\label{eq:factor}
\end{equation}
Let
\[
\gamma_R
=\min_{\substack{|k|,|m|,|n|\le R\\D_0^\sigma=0,\ \Gamma^\sigma\neq0}}
|\Gamma^\sigma|>0.
\]
For sufficiently large $j$,
\begin{equation}
|D_{\alpha_j}^\sigma|\ge\frac{\gamma_R}{2}\alpha_j^2,
\label{eq:secondarydivisor}
\end{equation}
so the corrector is $O_R((f_j\alpha_j^2)^{-1})$.

Finally, on the persistent set, $D_{\alpha_j}^\sigma=0$ exactly. Only the coefficient $(1+\alpha_j^2|\check k|^2)^{-1}$ differs from its classical value, by $O_R(\alpha_j^2)$.

Define
\begin{equation}
B_{\mathrm{pers}}=B_I+B_{II}+B_{\mathrm{eq},III},
\label{eq:Bpers}
\end{equation}
where $B_{\mathrm{eq},III}$ is the strict resonant sum restricted to
\[
|\check k|=|\check m|=|\check n|,
\qquad
\sigma_k=\sigma_m=\sigma_n.
\]
Here $B_{\mathrm{pers}}$ denotes the ordered bilinear sum, with
both input orderings included in the catalytic sector. By
Proposition~\ref{prop:eqcancel}, its quadratic restriction is
\begin{equation}
 B_{\mathrm{pers}}(z,z)
 =B_I(\bar z,\bar z)+B_{II}(\bar z,z^\perp).
 \label{eq:persquad}
\end{equation}
We retain the ordered sum for estimates with distinct inputs.

\begin{theorem}\label{thm:persistent}
Assume the hypotheses and uniform bound \eqref{eq:uniformsmooth} of
Theorem~\ref{thm:finiteconv}.  If
\[
 \alpha_j\to0,\qquad f_j\to\infty,\qquad
 \lambda_j=f_j\alpha_j^2\to\infty,
\]
then on every fixed interval $[0,T]$,
\begin{equation}
 v_j\longrightarrow z
 \quad\hbox{in}\quad
 C([0,T];H^r)\cap L^2(0,T;H^{r+1}),
\label{eq:persistentconv}
\end{equation}
where $z(0)=V_0$ and
\begin{equation}
 z_t+\nu Az=B_{\mathrm{pers}}(z,z)+P_bF.
\label{eq:persistentlimit}
\end{equation}
By \eqref{eq:persquad}, the barotropic equation is autonomous and
the baroclinic equation is linear once $\bar z$ is known.
No additional condition such as $f_j\alpha_j^4\to0$ is required.
\end{theorem}

\begin{proof}
Fix $R$.  We split the finite collection of triads into
\begin{align*}
 \mathcal N_R^{(0)}
 &=\{D_0^\sigma\ne0\},\\
 \mathcal N_R^{(1)}
 &=\{D_0^\sigma=0,\ \Gamma^\sigma\ne0\},\\
 \mathcal P_R
 &=\{D_0^\sigma=0,\ \Gamma^\sigma=0\}.
\end{align*}
By Theorem~\ref{thm:rigidity}, $\mathcal P_R$ is exactly the union of the
two-dimensional, catalytic, and equilateral common-polarization strict
interactions.

On $\mathcal N_R^{(0)}$, as in \eqref{eq:finiteNRdiv},
\[
 |D_{\alpha_j}^\sigma|\ge\delta_R/2.
\]
On $\mathcal N_R^{(1)}$, write
\[
 D_{\alpha_j}^\sigma
 =-\alpha_j^2
   \left(\Gamma^\sigma-\alpha_j^2H_{\alpha_j}^\sigma\right).
\]
Since the set is finite,
\[
 \gamma_R:=\min_{\mathcal N_R^{(1)}}|\Gamma^\sigma|>0.
\]
For $j$ large enough,
\begin{equation}
 |D_{\alpha_j}^\sigma|
 \ge \frac{\gamma_R}{2}\alpha_j^2,
 \qquad (k,m,n,\sigma)\in\mathcal N_R^{(1)}.
\label{eq:detunedlower}
\end{equation}
Notice that \eqref{eq:detunedlower} uses the exact factorization of
$D_\alpha^\sigma$ and not an additive approximation of $fD_\alpha^\sigma$.
Therefore it remains valid regardless of the size of $f_j\alpha_j^4$.

Define the combined oscillatory corrector
\begin{equation}
 (\rho_{j,R}^{\infty})_n
 =-i\!\!\sum_{\mathcal N_R^{(0)}\cup\mathcal N_R^{(1)}}
 \frac{e^{if_jtD_{\alpha_j}^\sigma}}
 {D_{\alpha_j}^\sigma}
 \mathcal Q_{\alpha_j,kmn}^\sigma
 (\widehat v_{j,k},\widehat v_{j,m}).
\label{eq:rhoinfty}
\end{equation}
Differentiation gives the analogue of \eqref{eq:rhoidentity}.  From the two
divisor bounds,
\begin{equation}
 \frac1{f_j}
 \left(\|\rho_{j,R}^{\infty}\|_r
       +\|g_{j,R}^{\infty}\|_r\right)
 \le C_R\left(\frac1{f_j}
       +\frac1{f_j\alpha_j^2}\right).
\label{eq:rhoinftybound}
\end{equation}
The forcing corrector is exactly \eqref{eq:forcecorrector} and contributes
$O_R(f_j^{-1})$.

On $\mathcal P_R$, Theorem~\ref{thm:rigidity} and the exact catalytic
identities give $D_{\alpha_j}^\sigma=0$ for every $j$.  Thus there is no
phase error.  The only difference from the limiting coefficient is
\[
 \frac1{1+\alpha_j^2|\check k|^2}-1,
\]
and hence
\begin{equation}
 \|[B_{\alpha_j,R}^{pers}-B_{pers,R}](a,b)\|_r
 \le C_R\alpha_j^2\|a\|_r\|b\|_r.
\label{eq:perscoeff}
\end{equation}

Subtracting the projected equation for $z$ from the projected prelimit
equation and setting
\[
 y_{j,R}^{\infty}
 =\PR(v_j-z)
 -\frac1{f_j}\left(\rho_{j,R}^{\infty}+\rho_{j,R}^{F}\right)
\]
gives
\begin{align}
 \partial_ty_{j,R}^{\infty}+\nu Ay_{j,R}^{\infty}
 ={}&
 B_{pers,R}(\widehat v_j,y_{j,R}^{\infty})
 +B_{pers,R}(y_{j,R}^{\infty},\widehat z)
 \nonumber\\
 &+\mathcal E_{j,R}^{pers}
 +\frac1{f_j}G_{j,R}^{\infty}
 +g_{j,R}^{tr}-g_{\infty,R}^{tr},
\label{eq:yinfty}
\end{align}
where, by \eqref{eq:perscoeff},
\[
 \|\mathcal E_{j,R}^{pers}\|_r
 \le C_R\alpha_j^2,
\]
and by \eqref{eq:rhoinftybound},
\[
 \frac1{f_j}\|G_{j,R}^{\infty}\|_r
 \le C_R\left(\frac1{f_j}
       +\frac1{f_j\alpha_j^2}\right).
\]
The same $H^r$ stability estimate as in Step 5 of
Theorem~\ref{thm:finiteconv} yields
\begin{align}
 \frac{\dd}{\dd t}\|y_{j,R}^{\infty}\|_r^2
 +\nu\|y_{j,R}^{\infty}\|_{r+1}^2
 \le{}&
 a_j(t)\|y_{j,R}^{\infty}\|_r^2
 +C_R\alpha_j^4
 \nonumber\\
 &+\frac{C_R}{f_j^2}
 +\frac{C_R}{(f_j\alpha_j^2)^2}
 +CM_\sigma^4R^{2(r+1-\sigma)}.
\label{eq:yinftyenergy}
\end{align}
Again $\sup_j\int_0^Ta_j(t)\,\dd t<\infty$.  The corrected initial error
has the same order as the corrector.  Gronwall's inequality, followed by
taking $j\to\infty$ at fixed $R$ and then $R\to\infty$, proves
\eqref{eq:persistentconv}.  The three finite-mode quantities
\[
 \alpha_j^2,\qquad f_j^{-1},\qquad(f_j\alpha_j^2)^{-1}
\]
all tend to zero by hypothesis.  No estimate of $f_j\alpha_j^4$ is used.
\end{proof}

\begin{theorem}[Global regularity of the persistent effective system]
\label{thm:globalpers}
The persistent system \eqref{eq:persistentlimit} is globally regular under
the same data assumptions as the classical resonant system.
\end{theorem}

\begin{proof}
By \eqref{eq:persquad} the system splits as
\begin{align*}
 \partial_t\bar z+\nu A\bar z&=B_I(\bar z,\bar z)+P_bF,\\
 \partial_t z^\perp+\nu Az^\perp&=B_{II}(\bar z,z^\perp).
\end{align*}
The first equation is the globally regular two-dimensional
three-component system of Theorem~\ref{thm:globalmu}.
For the second, every catalytic interaction with baroclinic output
preserves the length of the baroclinic wavevector. Thus each shell
$|\check n|=\rho$ evolves independently. Let $h_\rho$ be the
projection of $z^\perp$ onto this shell. The coefficient of $\varepsilon^2$ in the classical
energy identity
\[
 \ip{\widetilde B_0(\bar z+\varepsilon h_\rho,
 \bar z+\varepsilon h_\rho)}{\bar z+\varepsilon h_\rho}=0
\]
is $\ip{B_{II}(\bar z,h_\rho)}{h_\rho}$ by the triangular
splitting in \eqref{eq:baroclinicmu}. Hence it vanishes.
Consequently the finite-dimensional shell equation gives
\[
 \|h_\rho(t)\|_{L^2}^2
 =e^{-2\nu\rho^2t}\|h_\rho(0)\|_{L^2}^2.
\]
Summing with Sobolev weights gives global bounds at every regularity
of the initial data. The shell equations give uniqueness and the
weighted tail bound gives continuity in the initial Sobolev space.
\end{proof}

\section{Unified three-regime classification}

The preceding results can be summarized in terms of $\lambda_j=f_j\alpha_j^2$:
\begin{center}
\begin{tabularx}{\textwidth}{@{}>{\raggedright\arraybackslash}p{0.26\textwidth}>{\raggedright\arraybackslash}X>{\raggedright\arraybackslash}p{0.23\textwidth}@{}}
\toprule
Scaling of $\lambda_j$ & Strict sector after pairing & Effective nonlinearity\\
\midrule
$\lambda_j\to0$ & classical sum, $D_0=0$ & $\widetilde B_0$\\
$\lambda_j\to\mu\in(0,\infty)$ & $D_0=0$ with phase $e^{-i\mu t\Gamma}$ & $\widetilde B_\mu(t)$\\
$\lambda_j\to\infty$ & zero by averaging and cancellation & $B_I+B_{II}$\\
\bottomrule
\end{tabularx}
\end{center}

The finite-$\mu$ equation can also be viewed as the autonomous classical resonant equation with the residual skew-dispersive term $\mu\partial_3\curl$. This representation shows that $\mu$ does not alter the nonlinear resonance graph after conjugation; rather, it records the first $\alpha$-correction to the inertial-wave phase.

In the strong-detuning regime, the two error scales
\begin{equation}
f^{-1}
\qquad\text{and}\qquad
(f\alpha^2)^{-1}
\label{eq:twoscales}
\end{equation}
have distinct origins. The first is the usual averaging scale of classically nonresonant interactions. The second is the slower scale of interactions that are classically resonant but split by the $\alpha$-dependent dispersion relation. Persistent interactions lie outside both averaging mechanisms.

Combining the rigidity and convergence results, we obtain the
following classification of the coupled singular limit.

\begin{theorem}\label{thm:three-regime}
Under the hypotheses of Theorem~\ref{thm:finiteconv}, let
$\lambda_j=f_j\alpha_j^2$.
\begin{enumerate}[label=\textup{(\roman*)}]
\item If $\lambda_j\to0$, then $v_j$ converges on every fixed time interval
to the classical BMN resonant solution.
\item If $\lambda_j\to\mu\in(0,\infty)$, then $v_j$ converges to
\eqref{eq:wmu}, equivalently after unitary conjugation to
\eqref{eq:autonomous}.
\item If $\lambda_j\to\infty$, then $v_j$ converges to the persistent
system \eqref{eq:persistentlimit}.
\end{enumerate}
In case \textup{(iii)} the strict sector contributes zero. The only
persistent strict triads have equal lengths and common polarization,
and their paired coefficients vanish.
\end{theorem}

\begin{proof}
Case (ii), including $\mu=0$, is Theorem~\ref{thm:finiteconv}.  At
$\mu=0$, \eqref{eq:Bmu} reduces to the classical resonant operator
$\widetilde B_0$, proving (i).  Case (iii) is
Theorem~\ref{thm:persistent}. The last assertion follows from
Theorem~\ref{thm:rigidity} and Proposition~\ref{prop:eqcancel}.
\end{proof}

\section{\texorpdfstring{Relation to near-resonance and LANS-$\alpha$ wave limits}{Relation to near-resonance and LANS-alpha wave limits}}

The present limit should be distinguished from finite-band near-resonance models. Cheng and Sakellaris \cite{ChengSakellaris2023} introduced near-resonance approximations for the classical rotating Navier--Stokes equations on arbitrary flat tori, retaining wavenumber-dependent bands of interactions and proving global well-posedness and approximation estimates. In contrast, the bandwidth in the present problem is not prescribed: it is generated by the $\alpha$-dependent frequency defect, and the distinguished scale follows from the simultaneous limit itself.

Seitz and Wingate \cite{SeitzWingate2026} derived fast quasi-geostrophic dynamics for a rotating-stratified LANS-$\alpha$ model and showed that $\alpha$ can substantially reorganize wave-wave resonances and energy pathways. Their setting contains rotation, stratification and a quasi-geostrophic scaling. The current analysis isolates the purely rotating viscous problem and identifies the specific coupled parameter $f\alpha^2$, together with a rigidity classification of the strict resonances that remain exact under removal of the $\alpha$-regularization.

\section{Discussion and open problems}

The convergence results above are naturally finite-horizon statements: for each $T>0$ one first chooses the Fourier cutoff and then the large-parameter threshold. Obtaining a single prelimit threshold that guarantees global regularity for an entire coupled sequence would require a restart argument uniform in absolute time. This stronger conclusion is not needed for the singular-limit classification developed here.

The equilateral persistent set depends on the Fourier lattice of the rectangular torus. The algebraic rigidity theorem is aspect-ratio independent, but a given torus may or may not contain nontrivial strict equilateral integer triads. Classifying such tori would describe the geometry of exact resonances.
By Proposition~\ref{prop:eqcancel}, the presence of these triads
does not change the strong-detuning equation.

The present formulation uses stationary forcing. Time-dependent forcing can be incorporated when its fast-mode content has sufficient temporal regularity for normal-form integration by parts. Resonantly modulated external forcing would require a separate classification.

Finally, it would be useful to quantify the approximation on parameter-dependent time intervals and to compare the three asymptotic regimes numerically. The transition from the classical resonant network to the persistent network as $f\alpha^2$ increases should be visible in triadic energy transfers.

\section{Conclusion}

The simultaneous limits of rapid rotation and vanishing Lagrangian regularization do not reduce to a trivial sequential limit. The first $\alpha$-correction to the inertial-wave frequency is quadratic in $\alpha$, and after multiplication by the rotation parameter it produces the distinguished quantity $f\alpha^2$. This yields three effective dynamics. For $f\alpha^2\to0$ one recovers the classical resonant rotating Navier--Stokes system. For $f\alpha^2\to\mu$, the resonant triads carry finite detuning phases, equivalently producing the residual skew operator $\mu\partial_3\curl$ after unitary conjugation. For $f\alpha^2\to\infty$, detuned strict interactions average out
and persistent strict interactions cancel in pairs. The remaining
catalytic coupling preserves each baroclinic shell, whose energy
decays at the viscous rate.

The rigidity theorem collapses what might appear to be a hierarchy of higher-order detunings into a sharp dichotomy: a strict classical resonance is either split at order $\alpha^2$ or remains exact to all orders. Combined with the BMN restricted-convolution framework, this permits a direct two-scale averaging theory without global small-divisor estimates. The resulting picture identifies a second oscillatory time scale and provides a coupled-limit extension of the classical theory of rapidly rotating Navier--Stokes flows.

\section*{Funding}
This work was
supported by the Hongik University new faculty research support fund.

\appendix
\section{Bookkeeping for the normal-form identities}
\label{app:normalform}

We record the sign convention used in the proofs.  If
\[
 R_n(t)
 =-i\sum_{\ell}
 \frac{e^{ifD_\ell t}}{D_\ell}Q_\ell(a_k(t),b_m(t)),
 \qquad D_\ell\ne0,
\]
then
\begin{align}
 \frac1f\partial_tR_n
 ={}&\sum_\ell e^{ifD_\ell t}Q_\ell(a_k,b_m)
 \nonumber\\
 &-\frac{i}{f}\sum_\ell
 \frac{e^{ifD_\ell t}}{D_\ell}
 \left[Q_\ell(\partial_ta_k,b_m)
       +Q_\ell(a_k,\partial_tb_m)\right].
\label{eq:signnormal}
\end{align}
Thus the first term on the right is exactly the oscillatory quadratic
interaction.  This convention is used in \eqref{eq:rhofinite} and
\eqref{eq:rhoinfty}.

For a stationary baroclinic force mode,
\[
 R_n^F(t)
 =i\sum_{\sigma=\pm1}
 \frac{e^{-i\sigma f\xi_{\alpha,n}t}}
 {\sigma\xi_{\alpha,n}}\Pi_n^\sigma F_n
\]
satisfies
\[
 \frac1f\partial_tR_n^F
 =\sum_{\sigma=\pm1}
 e^{-i\sigma f\xi_{\alpha,n}t}\Pi_n^\sigma F_n
 =[E_\alpha(ft)P_\perp F]_n.
\]
These identities explain why the corrected errors subtract
$f^{-1}R$ rather than $R$ itself.

\section{Example of a persistent strict triad}

On the cubic torus take
\[
k=(1,1,2),\qquad m=(1,-2,-1),\qquad n=(2,-1,1).
\]
Then $k+m=n$, all vertical components are nonzero, and
\[
|k|^2=|m|^2=|n|^2=6.
\]
For common polarization,
\[
D_\alpha
=\frac{2-1-1}{(1+6\alpha^2)\sqrt6}=0
\]
for every $\alpha\ge0$. Thus this is a strict, noncatalytic member of the persistent set. Its two ordered coefficients
are proportional to $\sqrt{6}/(1+6\alpha^2)$ times opposite cross
products for positive polarization. Their sum is zero for either
common polarization.

\end{document}